\documentclass{amsart}
\usepackage{graphicx} 
\usepackage{amsmath, amssymb, amsthm,amsaddr}
\usepackage{hyperref}
\usepackage[only,llbracket,rrbracket]{stmaryrd}
\usepackage{mathtools, bbm}
\usepackage[margin=1in]{geometry}
\usepackage{enumitem}
\usepackage{xcolor}
\usepackage{tikz-cd}
\usepackage{mathrsfs}
 
\theoremstyle{plain}
\newtheorem{theorem}{Theorem}[section]
\newtheorem{proposition}[theorem]{Proposition}
\newtheorem{lemma}[theorem]{Lemma}
\newtheorem{corollary}[theorem]{Corollary}
 
\theoremstyle{definition}
\newtheorem{definition}[theorem]{Definition}
\newtheorem{remark}[theorem]{Remark}

\newtheorem{manualtheoreminner}{Theorem}
\newenvironment{manualtheorem}[1]{%
  \renewcommand\themanualtheoreminner{#1}%
  \manualtheoreminner
}{\endmanualtheoreminner}
 
\newcommand{\meet}{\bigtriangleup}   
\newcommand{\join}{\bigtriangledown} 
\newcommand{\bigjoin}{\mathop{\vcenter{\hbox{\scalebox{1.25}{\ensuremath{\bigtriangledown}}}}}\displaylimits}
\newcommand{\bigmeet}{\mathop{\vcenter{\hbox{\scalebox{1.25}{\ensuremath{\bigtriangleup}}}}}\displaylimits}
\newcommand{\ijoin}{\mathop{\vcenter{\hbox{\scalebox{1.1}{\ensuremath{\bigtriangledown}}}}}\nolimits}

\newcommand{\comp}[1]{{\raisebox{0.15ex}{\ensuremath{\scriptstyle\sim}}}\mkern1mu #1}   
\newcommand{\zero}{0}
\newcommand{\one}{1}
 
\newcommand{\Lba}{\mathcal{L}_{\mathrm{BA}}}    
\newcommand{\BA}{\mathcal{B}}                    
\newcommand{\dom}{\mathbb{B}}                            
\newcommand{\ABA}{T_{\mathrm{ABA}}}                 
 
\newcommand{\vx}{\bar{x}}           
\newcommand{\pset}{\bar{c}}         
 
\newcommand{\Def}{\overline{\mathrm{Def}}(\BA)}                 
\newcommand{\Defq}{\widetilde{\mathrm{Def}}}    
\newcommand{\vty}[1]{V_{#1}}                    
\newcommand{\Gring}{K_0}

\newcommand{\Defc}[2]{\operatorname{Def}^{\overline{#1}}_{#2}} 
\newcommand{\Atc}[2]{\mathrm{At}^{\overline{#1}}_{#2}}
\newcommand{\Varc}[2]{\mathrm{Var}^{\overline{#1}}_{#2}}
\newcommand{\pos}{P}
\newcommand{\negg}{N}
\newcommand{\core}{\operatorname{Core}}
\newcommand{\lb}{\llbracket}
\newcommand{\rb}{\rrbracket}

\newcommand{\var}{\mathcal{L}}
\newcommand{\varn}{\mathcal{L}_n}
\newcommand{\vare}{\mathcal{L}^*}
\newcommand{\varen}{\mathcal{L}_n^*}
\newcommand{\sd}{\mathbin{\ominus}}
\newcommand{\Gr}{\operatorname{Gr}}

\newcommand{\two}{\mathbf{2}}
\newcommand{\gen}[1]{\langle #1 \rangle}

\newcommand{\patt}{\sigma}
\newcommand{\vatom}[1]{\vx^{#1}}
\newcommand{\bpiece}[2]{\gamma_{#1,#2}}
\newcommand{\pidx}{\Gamma}
\newcommand{\supp}{\operatorname{supp}}

\newcommand{\W}[1]{W(#1)}
\newcommand{\calC}{\mathcal{C}}
\newcommand{\Defn}[1]{\operatorname{Def}(\dom^{#1})}

\title[Grothendieck ring of atomless boolean algebras]{An implicit function theorem for definable sets and the Grothendieck ring of atomless boolean algebras}
\author[Kuber, Ramesh, Shukla, Ukidve]{Amit Kuber$^{a}\dagger$, Naren Ramesh$^{b}$, Himanshu Shukla$^{a}$ and Aneesh Ukidve$^{c}$}

\address{$^a$Department of Mathematics, Indian Institute of Technology Kanpur, India\\$^b$Faculty of Arts \& Science, University of Toronto, Canada\\$^c$School of Mathematical Sciences, National Institute of Science Education and Research, India \\$\dagger$ORCID: 0000-0003-4812-1234}
\email{askuber@iitk.ac.in, naren.rameshb@gmail.com, hshukla.math04@gmail.com, ukidveaneesh@gmail.com}

\date{}


\begin{document}

\begin{abstract}
We prove an implicit function theorem for definable sets in atomless boolean algebras. It states that an atom of the boolean algebra of sets definable over a fixed, finite set of parameters is the graph of a function given by terms when its fibre over a point is a singleton. We go on to show that the model-theoretic Grothendieck ring of an atomless boolean algebra is isomorphic to the monoid ring over $\mathbb{Z}$ of the ordered monoid of nonempty varieties, up to bijections given by terms. A consequence of this is that atomless boolean algebras satisfy the pigeonhole principle for definable sets and definable bijections, and their Grothendieck rings are partially ordered.
\end{abstract}

\begin{abstract}
	We establish a definable analogue of the implicit function 
	theorem for an atomless boolean algebra $\mathcal{B}$. We use this to show that the Grothendieck ring, $K_0(\mathcal{B})$, is isomorphic to an integral monoid ring $\mathbb{ZM}$, where $\mathbb M$ is the multiplicative monoid of the (boolean) varieties up to (boolean) polynomial bijections. In fact, we show that the Grothendieck 
    semiring of $\mathcal{B}$ is cancellative, and thus it follows that $\mathcal{B}$ satisfies the definable pigeonhole principle.
\end{abstract}

\maketitle

\section{Introduction}

The model-theoretic Grothendieck ring $K_0(M)$ of a structure $M$, introduced by Kraj\'{\i}\v{c}ek and Scanlon~\cite{Kra}, classifies its definable sets up to definable bijection, and was originally motivated by the Grothendieck ring of varieties from the theory of motivic integration~\cite{Kontsevich}. If the theory of $M$ admits some form of elimination of quantifiers, then the \textit{transfer principle}~\cite[Question~8.3.2]{kuberthesis} asks if a good set of ``generators'' for the groupoid of definable sets and definable bijections, along with boolean relations between them, yield a presentation for the Grothendieck ring $K_0(M)$. The transfer principle has been tested for the case of modules~\cite{Kuber1} and dense linear orders~\cite{SJK}, and found the answer to be positive. Since the theory of atomless boolean algebras is complete and admits a full elimination of quantifiers, in this paper we successfully test the transfer principle for this theory by computing the Grothendieck ring for any atomless boolean algebra. 


Grothendieck rings have been computed for several structures. The Grothendieck ring of any finite structure is $\mathbb{Z}$. The Grothendieck ring of a real closed field is also $\mathbb Z$, but that of the field of complex numbers is a large complicated ring that is not a integral domain~\cite{Kra}, \cite{poonen2002grothendieck}; in fact, the latter has been shown to be isomorphic to the Grothendieck ring of complex varieties~\cite{BekeNicaiseSebag2016}. The Grothendieck ring of the ordered group $(\mathbb{Q}; +, <)$ was shown to be $\mathbb{Z}[T]/(T^2 + T)$~\cite{KageyamaFujita}, while the Grothendieck rings of the ordered subgroups of $\mathbb{Q}$ have been computed in~\cite{BhardwajMoonen}. Non-trivial Grothendieck rings of any finite characteristics have been shown to exist in~\cite{elbaz2020grothendieckringfinitecharacteristic}. The Grothendieck ring of pairing functions without cycles has also been shown non-trivial~\cite{Elbaz}.
 On the other end of the spectrum, Grothendieck rings of several structures are known to be trivial, e.g., the fields of $p$-adic numbers~\cite{CluckersHaskell}, certain fields of Laurent series~\cite{CluckersLaurent}, non-divisible ordered abelian groups~\cite{BSV}, and Presburger groups~\cite{CluckersHalupczok}; for some of these cases, the Grothendieck semirings have been computed. In another direction, higher model-theoretic $K$-groups were defined in~\cite{kuberthesis}, and $K_1$ of some modules is computed in~\cite{BK, BK2}.


\subsection{Grothendieck ring of an atomless boolean algebra}
\label{subsec:background}

Let $\Lba := (\join, \meet, \comp{}, \zero, \one)$ be the language of boolean algebras, where $\join$ and $\meet$ are the binary function symbols denoting join and meet respectively, and $\comp{}$ is the unary function symbol denoting the complement. Throughout, $\BA$ is a boolean algebra with domain $\dom$. By an abuse of notation, the symbols of $\Lba$ also denote their interpretations in $\BA$. For $a, b \in \dom$, say $a \le b$ if $a \meet b = a$, which is a partial order on $\dom$ with least element $\zero$ and greatest element $\one$, in which $a \meet b$ and $a \join b$ are the greatest lower bound and the least upper bound of $a$ and $b$ respectively. Recall that $a \le b$ if and only if $a \meet \comp{b} = \zero$. We write $a < b$ if $a \le b$ and $a \neq b$, and say $a$ and $b$ are disjoint if $a \meet b = \zero$. An \emph{atom} of $\BA$ is a minimal element of $\dom \setminus \{\zero\}$, and $\BA$ is \emph{atomic} if every nonzero element of $\dom$ is above an atom. We assume throughout that $\BA$ is \emph{atomless}, meaning that for every $a(\neq0) \in \dom$ there is $b \in \dom$ with $\zero < b < a$, and $\ABA$ denotes the $\Lba$-theory of atomless boolean algebras with at least two elements. The theory $\ABA$ is complete and admits full quantifier elimination \cite{Tarski, CK}.

Now we recall the construction of the Grothendieck ring of $\BA$. Let $\Defn{n}$ be the boolean algebra of all subsets of $\dom^n$ definable with parameters from $\dom$, and let $\displaystyle\Def:=\bigcup_{n\geq 1}\Defn n$. For $D, E \in \Def$, a \emph{definable bijection} $f \colon D \to E$ is a bijection whose graph belongs to $\Def$. Let $\Defq(\BA)$ denote the set of definable bijection equivalence classes, $[D]$, as $D$ varies in $\Def$. Each $D \subseteq \dom^n$ is in definable bijection with $D \times \{a\}  \subseteq \dom^{n+1}$ for each $a \in \dom$ so any two distinct classes have disjoint representatives. Given $D, E \subseteq \Def$ for some $n$, we set $[D] + [E] := [(D \times \{\zero\}) \cup (E \times \{\one\})]$ and $[D] \cdot [E] := [D \times E]$, thus making $\Defq(\BA)$ a commutative semiring with zero $[\emptyset]$ and identity $[\{\zero\}]$. The \emph{Grothendieck ring} $\Gring(\BA)$ of $\BA$ is the ring obtained from this semiring by taking the group completion of its underlying additive monoid.



\subsection{Main contributions}
\label{subsec:results}

The sets defined by atomic formulas, aptly called \textit{varieties} since they are indeed the
zero-sets of polynomials over $\BA$ when it is regarded as a boolean ring,  play the role of generators of the groupoid of definable sets for $\BA$. We also 
define \textit{polynomial bijections}, borrowing nomenclature once again from the 
ring structure, which are the appropriate notion of equivalence 
between varieties. For a fixed finite parameter set $\overline{c}$, 
a $\overline{c}$-polynomial is a map defined component-wise by 
$\overline{c}$-terms. We show that the collection of varieties satisfies several 
crucial properties:

\begin{enumerate}
	\item Varieties are closed under intersections, products
		and projections.

	\item Every definable subset of $\dom^n$ can be expressed as a 
		finite boolean combination of varieties in $\dom^n$.

	\item No variety can be expressed as a finite union of other varieties.

	\item Definable injective maps from ``cores'' of varieties extend to polynomial maps
        defined on the entire variety.
\end{enumerate}

While properties $(1)$, $(2)$, and $(3)$ are easy to observe/prove (Remark~\ref{rem:closure}, Proposition~\ref{prop:generic}), property $(4)$ is obtained as a corollary of our first major contribution, the titular \textit{implicit 
function theorem}. In order to state the latter, we introduce some notations and definitions. For a finite parameter set $\overline{c}$, the set of $\overline{c}$-definable subsets of $\dom^n$, denoted $\Defc{c}{n}$, is finite 
and hence atomic (Proposition~\ref{prop:deffinite}). 
Let $\Varc{c}{n}$ and $\Atc{c}{n}$ denote the set 
of varieties and the set of atoms in $\Defc{c}{n}$ 
respectively. For a definable set, we also state the Ambient Uniqueness Property (AUP), which captures the property of a set `behaving like the graph of a function
at a point'. More precisely, a point $\overline{a} \in \dom^n$ is said to have the AUP in a set $D \in \Defc{c}{n+m}$, if there is a unique $\overline{b} \in \dom^m$ such that $(\overline{a}, \overline{b}) \in D$. Now we are ready to state our counterpart to the classical implicit function theorem.

\begin{manualtheorem}{1}[Implicit Function Theorem]\label{thm:1}
	Let $V\in \Varc{c}{n+m}$ be defined by the formula 
	$t(\overline{x},\overline{y}) = 0$. Let $(\overline{a},\overline{b}) \in V$ and
    $A \subseteq V$ be the unique atom in $\Defc{c}{n+m}$ that contains $(\overline{a},\overline{b})$ . If $\overline{a}$ 
	has the AUP in $A$, then there is a $\pset$-polynomial $\eta: \dom^n \to \dom^m$, such that $A$ is the graph of $\eta$, restricted to the appropriate domain.
\end{manualtheorem}

The theorem is a direct analogue of the classical implicit function
theorem, with the atom playing the role of an open neighbourhood and
the AUP acting as the Jacobian condition. Our second major
theorem completes the computation of the Grothendieck ring. Its 
proof closely follows a recipe from \cite{Kuber1}, by carefully 
replacing $pp$-sets in the module case with varieties thanks to properties $(1)\text{-}(4)$ above. We show that the Grothendieck ring is completely 
characterised by the multiplicative monoid $\mathbb M$ of varieties up to polynomial 
bijections under Cartesian product.

\begin{manualtheorem}{2}\label{thm:2}
	The Grothendieck ring $K_0(\BA)$ is isomorphic to the integral
	monoid ring $\mathbb{ZM}$.
\end{manualtheorem}

The finiteness of $\Defc{c}{n}$ (Proposition \ref{prop:deffinite}) allows us to show that $\mathbb{M}$ is an ordered monoid. The partial order plays a key role in proving that the natural map $\Defq(\BA) \to K_0(\BA)$ is
injective (Theorem \ref{thm:evInj}). As a consequence, we show that the semiring
$\Defq(\BA)$ is cancellative (Corollary \ref{cor:cancel}) and that $\BA$ satisfies (Corollary \ref{cor:PHP}) the definable analogue of the pigeonhole
principle~\cite[Section~2]{Kra}.

\subsection{Outline}
\label{subsec:outline}



In Section~\ref{sec:prelim}, we recall quantifier elimination in a form that keeps track of parameters so that the sets that are definable with a fixed, finite set of parameters form a finite boolean algebra. We then show in Section~\ref{sec:varieties} that the set of varieties satisfies various closure properties (Remark~\ref{rem:closure}) and join-irreducibility (Proposition~\ref{prop:generic} and Corollary~\ref{cor:coverunion}). Section~\ref{sec:atoms} shows that the atoms of $\Defc{c}{n}$ are blocks (varieties with a finite number of proper subvarieties removed) and that they correspond to the nonempty varieties in $\Varc{c}{n}$. The proof of the Implicit Function Theorem (Theorem~\ref{thm:1}) and its consequence the Extension Theorem (Theorem~\ref{thm:ext}) is given in Section~\ref{sec:ift}. In Section~\ref{sec:colors}, we discuss the construction of the monoid $\mathbb{M}$ and prove that it forms an ordered monoid (Proposition~\ref{prop:MordMonoid}). In Section~\ref{sec:ring} we nativise the local and global characteristics of~\cite{Kuber1} to atomless boolean algebras and complete the proof of Theorem~\ref{thm:2}. Along the way, we also show that $\Defq(\BA)$ embeds into 
the Grothendieck ring (Theorem~\ref{thm:evInj}) and that $\BA$
satisfies the pigeonhole principle. 

\subsubsection{Notation}
\label{subsec:notation}


In the sequel, $\vx$ denotes the tuple $(x_1, \dots, x_n)$ of length $n$ unless specified otherwise, $\mathbb{N} := \{0, 1, 2, \dots\}$, $\sqcup$ denotes disjoint union and $\subsetneq$ denotes proper inclusion.
\section{Preliminaries}


\label{sec:prelim}

For $s \ge 1$, an \emph{$s$-partition} of $a \in \dom$ is a family $\{a_1, \dots, a_s\} \subseteq \dom$ of pairwise disjoint nonzero elements whose join is $a$.

We use atomlessness through the following lemma.

\begin{lemma}
\label{lem:split}
    Given $\zero \neq a \in \dom$ and $s \ge 1$, the element $a$ admits an $s$-partition.
\end{lemma}

\begin{proof}
    We use induction on $s$, with $\{a\}$ as the base case. Let $\{a_1, \dots, a_s\}$ be an $s$-partition of $a$. As $a_s \neq \zero$, there is $b \in \dom$ with $\zero < b < a_s$. The elements $b$ and $a_s \meet \comp{b}$ are disjoint with join $a_s$, and $a_s \meet \comp{b} \neq \zero$, as otherwise $a_s \le b$. Hence, $\{a_1, \dots, a_{s-1}, b, a_s \meet \comp{b}\}$ is an $(s+1)$-partition of $a$.
\end{proof}

All finitely generated subalgebras of $\BA$ are finite.

\begin{lemma}
\label{lem:fingen}
	For finite $\pset \subseteq \dom$, the subalgebra $\gen{\pset}$ of $\BA$ generated by $\pset$ is finite.
\end{lemma}

\begin{proof}
    We use induction on $|\pset|$, with $\gen{\emptyset} = \{\zero, \one\}$ as the base case. For $d \in \dom$, the set $\{ (u \meet d) \join (v \meet \comp{d}) : u, v \in \gen{\pset} \}$ is a subalgebra of $\BA$ containing $\pset \cup \{d\}$, since $\comp{((u \meet d) \join (v \meet \comp{d}))} = (\comp{u} \meet d) \join (\comp{v} \meet \comp{d})$. Moreover, $|\gen{\pset \cup \{d\}}| \le |\gen{\pset}|^2$.
\end{proof}

Fix a finite $\pset \subseteq \dom$ and set $\calC := \gen{\pset}$. Thanks to the above lemma, we assume that $\pset$ is the underlying set of $\calC$. A term or formula of $\Lba$ with parameters from $\pset$ is called a \emph{$\pset$-term} or a \emph{$\pset$-formula} respectively. Since $\calC$ is finite, it is atomic with its set of atoms $\mathrm{At}(\pset)=\mathrm{At}(\calC) := \{e_1, \dots, e_r\}$; we call $e_i$ the \emph{parameter atoms}. 
Let $\Defc{c}{n}$ denote the subalgebra of $\Defn n$ consisting of $\pset$-definable subsets of $\dom^n$. We prove in Proposition~\ref{prop:deffinite} that $\Defc c n$ is finite.

If $u$ is an element of $\dom$ or a variable, then set $u^{1} := u$ and $u^{-1} := \comp{u}$. A \emph{pattern} is a map $\patt \colon \{1, \dots, n\} \to \{-1, 1\}$. Let $\two^n$ denote the set of patterns. For $\bar{u} = (u_1, \dots, u_n)$ a tuple of elements or variables and $\patt \in \two^n$, let $\displaystyle\bar{u}^{\patt} := \bigmeet_{j=1}^{n} u_j^{\patt(j)}$. We call the term $\vatom{\patt}$ a \emph{variable atom}; its value at $\bar{a}$ is $\bar{a}^{\patt}$. The parameter atoms record the contribution of $\pset$ while the variable atoms record that of $\vx$. The two combine to form the basic pieces $\bpiece{\patt}{i}(\vx) := \vatom{\patt} \meet e_i$ for $(\patt, i) \in \pidx := \two^n \times \{1, \dots, r\}$. For $S \subseteq \pidx$, let $\displaystyle t_S(\vx) := \bigjoin_{(\patt, i) \in S} \bpiece{\patt}{i}(\vx)$.

The proof of the next result is straightforward, and hence is omitted.
\begin{lemma}
\label{lem:pieces}
    Let $\bar{a} \in \dom^n$ and $\gen{\bar{a}, \pset} := \gen{\pset \cup \{a_1, \dots, a_n\}}$. Then
    \begin{enumerate}
        \item $\bpiece{\patt}{i}(\bar{a}) \meet \bpiece{\tau}{i'}(\bar{a}) = \zero$ for $(\patt, i) \neq (\tau, i')$, and $t_{\pidx}(\bar{a}) = \one$;
        \item $t_S(\bar{a}) \join t_{S'}(\bar{a}) = t_{S \cup S'}(\bar{a})$, $t_S(\bar{a}) \meet t_{S'}(\bar{a}) = t_{S \cap S'}(\bar{a})$ and $\comp{t_S(\bar{a})} = t_{\pidx \setminus S}(\bar{a})$ for $S, S' \subseteq \pidx$;
        \item $a_j = t_{\{ (\patt, i) \in \pidx : \patt(j) = 1 \}}(\bar{a})$ for $1 \le j \le n$, and $c_j = t_{\{ (\patt, i) \in \pidx : e_i \le c_j \}}(\bar{a})$ for $c_j \in \pset$; and
        \item the underlying set of $\gen{\bar{a}, \pset}$ is $\{ t_S(\bar{a}) : S \subseteq \pidx \}$ and $\mathrm{At}(\gen{\bar{a}, \pset}) = \{ \bpiece{\patt}{i}(\bar{a}) : (\patt, i) \in \pidx \} \setminus \{\zero\}$.
    \end{enumerate}
\end{lemma}

    



Part (1) of the above lemma gives that the nonzero elements of $\{\bpiece{\patt}{i}(\bar{a}) : (\patt, i) \in \pidx\}$ form an $s$-partition of $\one$ for some $s \ge 1$. The information $\bar{a}$ contributes to this partition is recorded by the pieces it keeps alive.


\begin{definition}
\label{def:supp}
    For $\bar{a} \in \dom^n$, let $\supp(\bar{a}) := \{ (\patt, i) \in \pidx : \bpiece{\patt}{i}(\bar{a}) \neq \zero \}$. Say that $S \subseteq \pidx$ is \emph{admissible} if $S \cap (\two^n \times \{i\}) \neq \emptyset$ for $1 \le i \le r$.
\end{definition}

The support of any $\bar{a} \in \dom^n$ is admissible since $t_{\two^n \times \{i\}}(\bar{a}) = e_i \neq \zero$ by Lemma~\ref{lem:pieces}(3). 
The converse of this statement uses atomlessness through Lemma~\ref{lem:split}.

\begin{lemma}
\label{lem:realise}
    A set $S \subseteq \pidx$ is admissible if and only if $S = \supp(\bar{a})$ for some $\bar{a} \in \dom^n$.
\end{lemma}

\begin{proof}
    As discussed above, we only need to prove the forward implication. Let $S\subseteq\Gamma$ be admissible. Set $S_i := \{ \patt \in \two^n : (\patt, i) \in S \}$ for $1 \le i \le r$. Admissibility of $S$ ensures that $|S_i|\geq 1$ for each $i$. Thanks to Lemma~\ref{lem:split}, there is a $|S_i|$-partition $\{f_{\patt, i}\mid\sigma\in S_i\}$ of $e_i$.



    Since the parameter atoms are pairwise disjoint, $f_{\patt, i} \le e_i$, and each $\{f_{\patt, i}\mid\patt\in S_i\}$ is a $|S_i|$-partition of $e_i$, we have $f_{\patt, i} \meet f_{\tau, i'} = \zero$ for distinct $(\patt, i), (\tau, i') \in S$.

    Now we are ready to construct a candidate tuple $\bar {a}\in\dom^n$ whose support will be $S$. Let $\displaystyle a_j := \bigjoin_{(\patt, i) \in S, \, \patt(j) = 1} f_{\patt, i}$ for $1 \le j \le n$. For $(\tau, i) \in S$, note that $a_j \meet f_{\tau, i}=\begin{cases}f_{\tau, i}&\text{if }\tau(j) = 1;\\\zero&\text{otherwise}.\end{cases}$ Hence, $f_{\tau, i} \le \bar{a}^{\tau}$ and $f_{\tau, i} \meet \bar{a}^{\patt} = \zero$ for $\patt \neq \tau$. Together with $\displaystyle e_i = \bigjoin_{\tau \in S_i} f_{\tau, i}$, this yields $\bpiece{\patt}{i}(\bar{a}) =\begin{cases} f_{\patt, i}&\text{if }\patt \in S_i;\\0&\text{otherwise.}\end{cases}$ In other words, $\supp(\bar{a}) = S$.
\end{proof}

\begin{proposition}
\label{prop:termform}
    For every $\pset$-term $t(\vx)$ there exists a unique $S_t \subseteq \pidx$ with $t(\bar{a}) = t_{S_t}(\bar{a})$ for every $\bar{a} \in \dom^n$.
\end{proposition}

\begin{proof}

    We prove the existence of $S_t$ by induction on the complexity of $t$. If $t$ is a variable $x_j$ or a parameter $c_j \in \pset$, then Lemma~\ref{lem:pieces}(3) gives us the required subset. This covers the constant symbols $\zero$ and $\one$ as well, as their values belong to $\pset$. Suppose $S_u$ and $S_v$ exist for $\pset$-terms $u(\vx)$ and $v(\vx)$. Then Lemma~\ref{lem:pieces}(2) shows that $S_u \cup S_v$, $S_u \cap S_v$ and $\pidx \setminus S_u$ serve for $u \join v$, $u \meet v$ and $\comp{u}$ respectively.

    Now we prove uniqueness. Since $\pidx$ is admissible, the above lemma yields $\bar{a}$ with $\supp(\bar{a}) = \pidx$. If $S \neq S'$, then without loss of generality there is $(\patt, i) \in S \setminus S'$, and Lemma~\ref{lem:pieces}(2) gives us $\bpiece{\patt}{i}(\bar{a}) \meet t_S(\bar{a}) = \bpiece{\patt}{i}(\bar{a}) \neq \zero = \bpiece{\patt}{i}(\bar{a}) \meet t_{S'}(\bar{a})$, meaning that $t_S(\bar{a}) \neq t_{S'}(\bar{a})$.
\end{proof}

\begin{corollary}
\label{cor:vanish}
	For a $\pset$-term $t(\vx)$ and $\bar{a} \in \dom^n$, $t(\bar{a}) = \zero \iff \supp(\bar{a}) \cap S_t = \emptyset$.
\end{corollary}

\begin{proof}
    By the above proposition, $\displaystyle t(\bar{a}) = \bigjoin_{(\patt, i) \in S_t} \bpiece{\patt}{i}(\bar{a})$, which is $\zero$ if and only if $\bpiece{\patt}{i}(\bar{a}) = \zero$ for every $(\patt, i) \in S_t$.
\end{proof}





The theory $\ABA$ admits complete elimination of quantifiers~\cite{Tarski, CK}, meaning that every $\Lba$-formula is equivalent modulo $\ABA$ to a quantifier-free $\Lba$-formula. The following theorem is a precise version of the complete elimination of quantifiers for $\ABA$ that follows from its proof, in which the quantifier-free formula uses no parameters outside $\pset$.

\begin{theorem}
\label{thm:qe}
    Every $A \in \Defc{c}{n}$ is defined by a quantifier-free $\pset$-formula.
\end{theorem}

For modules, the role of this theorem is played by the pp-elimination of quantifiers, by which every definable set is a boolean combination of pp-definable sets~\cite[Section~2.5]{Kuber1}.


The standard proof of quantifier elimination eliminates one existential quantifier at a time from a conjunction of atomic formulas and negated atomic formulas. Each atomic formula is equivalent to a formula of the form $t(\vx) = \zero$, and so is a finite conjunction of them. Any such special formula confines the quantified variable to an interval whose endpoints are $\pset$-terms in the free variables, whereas atomlessness turns the negated atomic formulas into quantifier-free conditions on $\pset$-terms in the free variables $\vx$. Since no step introduces parameters outside $\pset$, the theorem follows. Since we need these details as well as the associated notations, we reproduce some of these steps below.

Since a quantifier-free formula is a boolean combination of atomic formulas, we begin by normalising the atomic formulas.

\begin{proposition}
\label{prop:atomic}
    Every atomic $\pset$-formula $\phi(\vx)$ is equivalent modulo $\ABA$ to $t(\vx) = \zero$ for a $\pset$-term $t(\vx)$.
\end{proposition}

\begin{proof}
    An atomic $\pset$-formula $\phi(\vx)$ is of the form $u(\vx) = v(\vx)$ for $\pset$-terms $u(\vx)$ and $v(\vx)$. Let $t(\vx) := (u(\vx) \meet \comp{v(\vx)}) \join (\comp{u(\vx)} \meet v(\vx))$. For $b, b' \in \dom$, we have $b \join b' = \zero$ if and only if $b = b' = \zero$, as $b, b' \le b \join b'$. Hence, for $\bar{a} \in \dom^n$, $t(\bar{a}) = \zero$ if and only if $u(\bar{a}) \meet \comp{v(\bar{a})} = \zero$ and $\comp{u(\bar{a})} \meet v(\bar{a}) = \zero$, meaning that $u(\bar{a}) \le v(\bar{a})$, and $v(\bar{a}) \le u(\bar{a})$. This is true if and only if $u(\bar{a}) = v(\bar{a})$. 
\end{proof}



Separating one variable from the others turns a formula of the form $t(\vx, y) = \zero$ into a pair of inequalities. 


\begin{proposition}
\label{prop:normalform}
    For a $\pset$-term $t(\vx,y)$, $\ABA \models \forall \vx  \forall y \,\big( t(\vx, y) = \zero \leftrightarrow t(\vx, \zero)\le y \le \comp{t(\vx, \one)}\big)$.
\end{proposition}

\begin{proof}
    An induction on the complexity of the term $t$ shows that $t(\vx, y) \meet y = t(\vx, \one) \meet y$ and $t(\vx, y) \meet \comp{y} = t(\vx, \zero) \meet \comp{y}$. The only nontrivial case is when $t = \comp{s}$, where $\comp{s} \meet y = y \meet \comp{(s \meet y)} = y \meet \comp{(s(\vx, \one) \meet y)} = \comp{s(\vx, \one)} \meet y$, and similarly for $\comp{y}$. Therefore we have that $t(\vx, y) = (t(\vx, \one) \meet y) \join (t(\vx, \zero) \meet \comp{y})$, which is $\zero$ if and only if $y \le \comp{t(\vx, \one)}$ and $t(\vx, \zero) \le y$.
\end{proof}

\begin{corollary}
\label{cor:qeatomic} 
    For a $\pset$-term $t(\vx, y)$, 
    $\ABA \models \forall \vx \, \exists y \, (t(\vx, y) = \zero \iff t(\vx, \zero) \meet t(\vx, \one) = \zero)$.
\end{corollary}

\begin{proof}
    Let $\bar{a}\in\dom^n$ for any $\BA\models\ABA$. By the above proposition, $\{ b \in \dom : t(\bar{a}, b) = \zero \} = \{ b \in \dom : t(\bar{a}, \zero) \le b \le \comp{t(\bar{a}, \one)} \}$. The set is nonempty if and only if $t(\bar{a}, \zero) \le \comp{t(\bar{a}, \one)}$, meaning, $t(\bar{a}, \zero) \meet t(\bar{a}, \one) = \zero$, and then $t(\bar{a}, \zero)$ belongs to it.
\end{proof}



The statements of this section yield that membership in a set of $\Defc{c}{n}$ is determined by the support of a tuple, and hence that $\Defc{c}{n}$ is finite. We will use this fact shortly in Section~\ref{sec:atoms} to decompose every set in $\Defc{c}{n}$ into its atoms.

\begin{proposition}
\label{prop:deffinite}
    Membership of a tuple $\bar{a} \in \dom^n$ in a set of $\Defc{c}{n}$ depends only on $\supp(\bar{a})$. As a consequence, $\Defc{c}{n}$ is a finite subalgebra of the power set of $\dom^n$.
\end{proposition}

\begin{proof}
    Let $A \in \Defc{c}{n}$. By Theorem~\ref{thm:qe}, $A$ is defined by a quantifier-free $\pset$-formula, which is a boolean combination of atomic $\pset$-formulas. By Proposition~\ref{prop:atomic}, each atomic formula is equivalent modulo $\ABA$ to $t(\vx) = \zero$ for a $\pset$-term $t(\vx)$, and by Corollary~\ref{cor:vanish}, whether $t(\bar{a}) = \zero$ depends only on $\supp(\bar{a})$. Hence, if $\bar{a}, \bar{b} \in \dom^n$ satisfy $\supp(\bar{a}) = \supp(\bar{b})$, then $\bar{a} \in A$ if and only if $\bar{b} \in A$. Therefore, $A$ is a union of sets of the form $\{\bar{a} \in \dom^n : \supp(\bar{a}) = S\}$ for $S \subseteq \pidx$. Since $\pidx$ is finite, we obtain finiteness of $\Defc{c}{n}$.
\end{proof}

\section{Varieties}

\label{sec:varieties}

The definable sets of $\BA$ are assembled, as finite boolean combinations, from a single fundamental family of sets consisting of \emph{varieties} (Definition~\ref{def:variety}), each one of which is a set defined by a single atomic formula. In this section, we prove the following properties of the family of varieties: their closure under finite intersections, products and projections to lower dimensions (Remark~\ref{rem:closure}), and that a variety is never covered by finitely many of its proper subvarieties (Proposition~\ref{prop:generic} and Corollary~\ref{cor:coverunion}).


\begin{definition}
\label{def:variety}
    A \emph{variety} in dimension $n$ is a subset of $\dom^n$ of the form $\vty{t(\vx)} := \{\bar{a} \in \dom^n : t(\bar{a}) = \zero\}$ for a term $t(\vx)$ with parameters from $\dom$. Let $\varn$ denote the set of varieties in dimension $n$, and let $\var := \displaystyle\bigcup_{n=1}^\infty\varn$. Further, let $\varen$ and $\vare$ denote $\varn \setminus \{\emptyset\}$ and $\var \setminus \{\emptyset\}$ respectively. We will use the letters $U, V, W, \dots$ to refer to elements of $\var$.
\end{definition}

Under the operations $\sd$ and $\meet$, where $a \sd b := (a \meet \comp{b}) \join (\comp{a} \meet b)$, the boolean algebra $\BA$ is a boolean ring with zero $\zero$ and identity $\one$, in which $a \join b = a \sd b \sd (a \meet b)$ and $\comp{a} = \one \sd a$. Hence, every $\pset$-term $t(\vx)$ defines the same function on $\dom^n$ as the corresponding polynomial in $\vx$ over this ring with coefficients from $\pset$, and $\vty{t(\vx)}$ is the zero set of this polynomial. This is why we call these sets varieties. They play the role of pp-definable sets of a module in \cite{Kuber1}.

Let $\Varc{c}{n}$ denote the set of varieties $\vty{t(\vx)}$ with $t(\vx)$ a $\bar{c}$-term. Since each term uses finitely many parameters, Lemma~\ref{lem:fingen} gives $\displaystyle \varn = \bigcup_{\bar{c}} \Varc{c}{n}$, where $\bar{c}$ ranges over the underlying sets of the finite subalgebras of $\BA$.

\begin{remark}\label{rem:closure}
The following closure properties of the set of varieties is immediate.
\begin{enumerate}
    \item Since $\vty{t(\vx)} \cap \vty{s(\vx)} = \vty{t(\vx) \join s(\vx)}$ for $\pset$-terms $t(\vx)$ and $s(\vx)$, $\Varc{c}{n}$ is a sub-meet-semilattice of $\Defc{c}{n}$.
    \item Since $\vty{t(\vx)} \times \vty{s(\bar{y})} = \vty{t(\vx) \join s(\bar y)}$ for $\pset$-terms $t(\vx)$ and $s(\bar{y})$ with disjoint variable sets, varieties are closed under finite Cartesian products.
    \item Let $\pi \colon \dom^{n+1} \to \dom^n$ denote the projection map onto first $n$ coordinates. It follows from Corollary~\ref{cor:qeatomic} that $\pi(V_{t(\vx, y)}) = \vty{t(\vx, \zero) \meet t(\vx, \one)}$ for a $\pset$-term $t(\vx,y)$. As a result, $\pi$ induces a map $\Varc{c}{n+1}\to\Varc{c}{n}$.
\end{enumerate}
\end{remark}

The pp-definable sets of modules have the same closure properties~\cite[Sections~2.5 and~4.2]{Kuber1}.

\begin{lemma}
\label{lem:vtysupp}
For $S \subseteq \pidx$, let $\W{S} := \{\bar{a} \in \dom^n : \supp(\bar{a}) \cap S = \emptyset\}$. Then
\begin{enumerate}
    \item $\Varc{c}{n} = \{\W{S} : S \subseteq \pidx\}$;
    \item the assignment $S \mapsto \W{S}$ is a strict order-reversing map; and
    \item $\W{S}$ is nonempty if and only if $\pidx \setminus S$ is admissible.
\end{enumerate}
\end{lemma}

\begin{proof}
Corollary~\ref{cor:vanish} gives us that $\vty{t} = \W{S_t}$. Conversely, $\W{S} = \vty{t}$ for the term $\displaystyle t(\vx) := \mathop{\ijoin}\limits_{(\patt, i) \in S} \bpiece{\patt}{i}(\vx)$. Its associated subset is $S$ by Proposition~\ref{prop:termform}. This establishes $(1)$ while $(2)$ is immediate from the definition of $W$. If $\bar{a} \in \W{S}$, then $\supp(\bar{a}) \subseteq \pidx \setminus S$, and supports are admissible, meaning that $\pidx \setminus S$ is admissible. Conversely, an admissible $\pidx \setminus S$ is realised as a support by Lemma~\ref{lem:realise} and a tuple realising it lies in $\W{S}$. This proves $(3)$.
\end{proof}





By the above lemma, a variety $\W{S}$ consists of the tuples whose support avoids $S$, and each proper subvariety forbids some further piece. A tuple whose support is $\pidx \setminus S$ therefore escapes every proper subvariety at once, which is the content of the next proposition.

\begin{proposition}
\label{prop:generic}
    Let $U \in \Varc{c}{n}$ be nonempty. There exists an $\bar{a} \in U$ that lies in no $V \in \Varc{c}{n}$ with $V \subsetneq U$. In other words, $U$ is not the union of finitely many of its proper subvarieties in $\Varc{c}{n}$.
\end{proposition}

\begin{proof}
    Since $U\neq\emptyset$, parts $(1)$ and $(3)$ of Lemma~\ref{lem:vtysupp} yield $S \subseteq \pidx$ such that $U = \W{S}$ and $\pidx \setminus S$ is admissible. Then Lemma~\ref{lem:realise} yields $\bar{a}\in U$ with $\supp(\bar{a}) = \pidx \setminus S$. Let $V \in \Varc{c}{n}$ satisfy $V \subsetneq U$. Write $V = \W{S'}$ by Lemma~\ref{lem:vtysupp}(1). Then $S \subsetneq S'$ thanks to Lemma~\ref{lem:vtysupp}(2). Therefore, $\supp(\bar{a}) \cap S' \neq \emptyset$ and $\bar{a} \notin V$.
\end{proof}



\begin{corollary}
\label{cor:coverunion}
    Let $U, V_1, \dots, V_k \in \Varc{c}{n}$ be varieties. If $U \subseteq V_1 \cup \cdots \cup V_k$, then $U \subseteq V_j$ for some $j \le k$.
\end{corollary}

The analogue of the above corollary for the pp-definable sets of a module holds when the theory $T$ of the module satisfies $T = T^{\aleph_0}$~\cite[Section~3.1]{Kuber1}, which is the condition assumed in~\cite[Section~3]{Kuber1}.


\section{Blocks and Atoms}

\label{sec:atoms}


The main objects of study in this section are \emph{blocks}, which are the sets obtained from a variety by removing a finite number of its proper subvarieties (Definition~\ref{def:block}). A block determines the variety it is obtained from, together with the maximal subvarieties removed from it (Proposition~\ref{rem:posneg}). Since $\Defc{c}{n}$ is a finite boolean algebra, every set in $\Defc{c}{n}$ is the disjoint union of the atoms of $\Defc{c}{n}$ contained in it. We show that these atoms are blocks (Proposition~\ref{prop:atomblock}) so that every set in $\Defc{c}{n}$ is a finite disjoint union of blocks. This gives us a correspondence between atoms and nonempty varieties (Corollary~\ref{prop:atomvar}), which will be useful when analyzing definable bijections.

The arguments of this section use only four properties of varieties: every definable set is a boolean combination of varieties (Theorem~\ref{thm:qe} and Proposition~\ref{prop:atomic}), only finitely many varieties are definable over a finite parameter set (Proposition~\ref{prop:deffinite}), varieties are closed under finite intersections (Remark~\ref{rem:closure}), and no variety is covered by finitely many of its proper subvarieties (Proposition~\ref{prop:generic} and Corollary~\ref{cor:coverunion}). Apart from finiteness, the pp-definable subsets of modules studied in \cite[Section~3]{Kuber1} have the same properties, and several results below are analogues of the results proved in that paper.

\begin{definition}
\label{def:block}
    A \emph{block} over $\pset$ in dimension $n$ is a set of the form $P \setminus (N_1 \cup \dots \cup N_k)$, with $k \ge 0$, $P, N_1, \dots, N_k \in \Varc{c}{n}$, $P \neq \emptyset$ and $N_j \subsetneq P$ for $1 \le j \le k$.
\end{definition}
\begin{remark}
Proposition \ref{prop:generic} ensures that each block is nonempty.    
\end{remark}

\begin{remark}\label{rem:blockpresent}
    Let $V, U_1, \dots, U_k \in \Varc{c}{n}$. Thanks to Corollary~\ref{cor:coverunion}, $\displaystyle V \not\subseteq \bigcup_{i=1}^{k} U_i$ if and only if $V \neq \emptyset$ and $V \not\subseteq U_i$ for $1 \le i \le k$. Under these equivalent hypotheses, $\displaystyle V \setminus \bigcup_{i=1}^{k} U_i = V \setminus \bigcup_{i=1}^{k} (U_i \cap V)$ is a block since $U_i \cap V \in \Varc{c}{n}$ by Remark~\ref{rem:closure}(1) and $U_i \cap V \subsetneq V$ for each $i$.
\end{remark}

\begin{definition}
A finite set $\alpha\subseteq\varen$ is an \emph{antichain} if for any two distinct $V,V'\in\alpha$, we have $V\not\subseteq V'$. Let $\mathcal A_n$ denote the set of all finite antichains in $\varen$ and $\displaystyle\mathcal A:=\bigcup_{n=1}^\infty\mathcal A_n$.
\end{definition}

\begin{remark}
If $B=P\setminus(N_1 \cup \dots \cup N_k)$ is a block, then the set $\alpha$ of $\subseteq$-maximal elements in $\{N_1,N_2,\hdots,N_k\}\setminus\{\emptyset\}$ is an antichain. Since each nonempty $N_j$ is contained in some element of $\alpha$, we get $B=P\setminus(\bigcup\alpha)$.
\end{remark}

A block determines its ``shape''.
\begin{proposition}\label{rem:posneg}
Suppose $P,P'\in\mathcal L$ and $\alpha,\alpha'\in\mathcal A$ satisfy $\bigcup\alpha\subsetneq P$ and $\bigcup\alpha'\subsetneq P'$. If $P \setminus(\bigcup\alpha)=P'\setminus(\bigcup\alpha')$, then $P=P'$ and $\alpha=\alpha'$. 
\end{proposition}

\begin{proof}
Since $P \setminus (\bigcup\alpha)=P' \setminus (\bigcup\alpha')$, we have $P\subseteq P'\cup(\bigcup\alpha)$. Since $(\bigcup\alpha)\subsetneq P$, Corollary \ref{cor:coverunion} yields $P\subseteq P'$. A symmetric argument gives $P'\subseteq P$, and hence we get $P=P'$. As a consequence, we have $\bigcup\alpha=\bigcup\alpha'$. Since $\alpha,\alpha'$ are antichains, a similar argument involving Corollary \ref{cor:coverunion} gives us $\alpha=\alpha'$.
\end{proof}

Thanks to the above proposition, given a block $B=P\setminus(\bigcup\alpha)$ with $\alpha$ an antichain, we call the variety $P(B):=P$ its \emph{positive part} while the antichain $N(B):=\alpha$ its \emph{negative part}.

\begin{remark}
\label{rem:defIsAtom}
Thanks to Proposition \ref{prop:deffinite}, the boolean algebra $\Defc{c}{n}$ is atomic. Let $\Atc{c}{n}$ be the set of atoms of $\Defc{c}{n}$. Every $D \in \Defc{c}{n}$ is a finite disjoint union of the elements of $\Atc{c}{n}$, and every $A \in \Atc{c}{n}$ satisfies $A \subseteq D$ or $A \cap D = \emptyset$.
\end{remark}

\begin{lemma}
\label{lem:dichotomy}
    Let $X \subseteq \dom^n$ satisfy $X \subseteq U$ or $X \cap U = \emptyset$ for every $U \in \Varc{c}{n}$. Then, $X \subseteq D$ or $X \cap D = \emptyset$ for every $D \in \Defc{c}{n}$.
\end{lemma}

\begin{proof}
    The sets $D \subseteq \dom^n$ with $X \subseteq D$ or $X \cap D = \emptyset$ are closed under complements, finite unions and finite intersections, and this family of sets contains $\Varc{c}{n}$ by hypothesis. Thanks to Theorem~\ref{thm:qe}, every $D \in \Defc{c}{n}$ is a boolean combination of sets in $\Varc{c}{n}$, and hence the result.
\end{proof}

\begin{proposition}
\label{prop:atomblock}
    Every $A \in \Atc{c}{n}$ is a block over $\pset$. As a consequence, every $D \in \Defc{c}{n}$ is a finite disjoint union of blocks over $\pset$.
\end{proposition}

\begin{proof}
Let $A \in \Atc{c}{n}$. Then for each $U \in \Varc{c}{n}$, we have $A \subseteq U$ or $A \cap U = \emptyset$. Let $P:=\bigcap\{U \in \Varc{c}{n}\mid A \subseteq U\}$ and $\alpha:=\{U \cap P\mid U \in \Varc{c}{n}, A \cap U = \emptyset\}$. Since $\Varc{c}{n}$ is finite thanks to Proposition~\ref{prop:deffinite}, we obtain that $\alpha\subseteq\Varc{c}{n}$, and $P\in\Varc{c}{n}$ thanks to Remark \ref{rem:closure}(1). As $\emptyset \neq A \subseteq P$ and $(\bigcup\alpha)\cap A=\emptyset$, we have $\bigcup\alpha\subsetneq P$. Therefore, $B:=P\setminus(\bigcup\alpha)$ is a block over $\pset$ with $A \subseteq B$.

Now we show that $B\subseteq A$. In view of the above lemma, it will be sufficient to show for each $U\in\Varc{c}{n}$ that either $B\subseteq U$ or $B\cap U=\emptyset$. Suppose $U \in \Varc{c}{n}$ satisfies $B \cap U\neq\emptyset$. Then, $P\cap U\neq\emptyset$. If $P\cap U\subsetneq P$, then $A\cap U=\emptyset$. By the definition of $\alpha$, we get $P\cap U\in\alpha$, and hence $B\cap U=\emptyset$, a contradiction. Therefore, $P\cap U=P$, i.e. $P\subseteq U$, as required. The last statement then immediately follows from Remark \ref{rem:defIsAtom}.
\end{proof}

Our next goal is to establish a bijection between $\Varc{c}{n}$ and $\Atc{c}{n}$.
\begin{definition}
\label{def:core}
    For a nonempty $V \in \Varc{c}{n}$, the \emph{core} of $V$ over $\pset$ is $$\core_{\pset}(V):= V \setminus \bigcup\{U \in \Varc{c}{n}:U \subsetneq V\},$$ where the union is finite by Proposition~\ref{prop:deffinite}.
\end{definition}
This definition is motivated by the definition of cores of pp-definable sets in \cite[Section~3.2]{Kuber1}. When the parameter set is determined by the context, we drop it from the notation and write $\core(V)$.

\begin{remark}
The core of a variety over $\pset$ is a block. However, unlike the positive part, the core depends on $\pset$. As an example, for $n = 1$, we have $\core_{\{\zero, \one\}}(\dom) = \dom \setminus \{\zero, \one\}$, but for $d \in \dom \setminus \{\zero, \one\}$, the singleton $\{d\} = \vty{(x_1 \meet \comp{d}) \join (\comp{x_1} \meet d)}$ is a proper subvariety of $\dom$ over $\{\zero, d, \comp{d}, \one\}$, so that $d \notin \core_{\{\zero, d, \comp{d}, \one\}}(\dom)$. 
\end{remark} 

The proof of Proposition \ref{prop:atomblock} shows that the atoms of $\Defc{c}{n}$ are precisely the cores of the varieties in $\Varc{c}{n}$.

\begin{corollary}
\label{prop:atomvar}
    The maps $\core$ and $\pos$ in the following diagram are inverses of each other:
    \[
    \begin{tikzcd}[column sep=large]
        \Varc{c}{n} \setminus \{\emptyset\} \arrow[r, shift left=0.7ex, "\core"] & \Atc{c}{n} \arrow[l, shift left=0.7ex, "\pos"].
    \end{tikzcd}
    \]
\end{corollary}




The same proof also shows the following.

\begin{corollary}
\label{cor:corecontain}
Let $V,U \in \Varc{c}{n}$ be nonempty. If $\core(V) \subseteq U$, then $V \subseteq U$.
\end{corollary}

The last result of this section is useful to study definable bijections between atoms.

\begin{proposition}
\label{prop:bijatom}
    Let $D \subseteq \dom^n$, $E \subseteq \dom^m$ and let $f \colon D \to E$ be a bijection with $\Gr(f) \in \Defc{c}{n+m}$. Then, $D \in \Defc{c}{n}$, $E \in \Defc{c}{m}$, and $\Gr(f) \in \Atc{c}{n+m} \iff D \in \Atc{c}{n} \iff E \in \Atc{c}{m}$.
\end{proposition}

\begin{proof}
    Let $\pi_1 \colon \dom^{n+m} \to \dom^n$ and $\pi_2 \colon \dom^{n+m} \to \dom^m$ be the projections onto the first $n$ and last $m$ coordinates respectively. Then, $D = \pi_1(\Gr(f))$ and $E = \pi_2(\Gr(f))$ are $\pset$-definable thanks to Theorem \ref{thm:qe}. 
    
    Since atoms are minimal non-empty definable sets, for the second statement, it will be enough to show that there is an inclusion-preserving bijection between $\{Y \in \Defc{c}{n} : Y \subseteq D\}$ and $\{Z \in \Defc{c}{m} : Z \subseteq E\}$. Note that for $X \subseteq \Gr(f)$, we have $X = \Gr(f) \cap (\pi_1(X) \times \dom^m)$. Hence, $X \mapsto \pi_1(X)$ is an inclusion-preserving bijection from $\{X \in \Defc{c}{n+m} : X \subseteq \Gr(f)\}$ onto $\{Y \in \Defc{c}{n} : Y \subseteq D\}$ with inverse $Y \mapsto \Gr(f) \cap (Y \times \dom^m)$. Composing this bijection with another obtained using $\pi_2$ completes the proof.
\end{proof}

\section{The Implicit Function Theorem}

\label{sec:ift}

To move towards the computation of the Grothendieck ring, we now try 
to study the definable bijections between definable sets. Throughout this section we continue to use $\overline{c}$ to denote a finite set of parameters that is suitable to define all the (finitely many) formulas required in the given context. We 
have seen from Remark~\ref{rem:defIsAtom} that a $\pset$-definable set is simply a 
disjoint union of $\pset$-atoms, so we restrict our attention to definable 
bijections between atoms.

It turns out that a $\pset$-definable bijection between two $\pset$-atoms is 
nothing but the restriction of a special type of map called a 
\textit{(boolean) $\pset$-polynomial map} (in DEfnc) between the corresponding positive
parts (which are varieties). To prove this, however, we first 
establish a model-theoretic analogue of the classical implicit 
function theorem in the case of atomless boolean algebras.

The classical implicit function theorem is the 
statement that in a level set $X \subseteq \mathbb{R}^{n + m}$, defined by the formula 
$f(\overline{x},\overline{y}) = 0$, if the Jacobian condition holds
at some point $(\overline{a},\overline{b}) \in X$, then in a
neighbourhood around that point, $X$ is the graph of a function. To
state the definable analogue of the implicit function theorem (IFT, for short) for atomless boolean algebras, we first 
present definable analogues for the neighbourhood of a point, and for the
Jacobian condition.

Since the neighbourhood of a point is essentially a `small' subset of
the whole set that contains that point, given any $\overline a\in \dom^n$, it seems natural to think of the unique atom in 
$\Defc{c}{n}$ that contains $\overline a$ as its neighbourhood. The 
analogue for the Jacobian condition is the following property.

\begin{definition}	
	Let $D \in \Defc{c}{n+m}$.
	Say that $\overline{a} \in \dom^n$ has the 
	\textit{Ambient Uniqueness Property} in $D$ (abbreviated henceforth as the
	AUP) if there exists a unique $\overline{b} \in \dom^m$ 
	such that $(\overline{a}, \overline{b}) \in D$. 
\end{definition}

\begin{remark}\label{AUP_proj}
	Suppose $V \in \Varc{c}{n+(m+1)}$ and $\overline{a}\in\dom^n$ has
	the AUP in $V$. Let $U$ be the projection of $V$ onto the first 
	$n+m$ coordinates ($U \in \Varc{c}{n + m}$ thanks to Remark~\ref{rem:closure}), then $\overline{a}$ has the AUP in $U$.
\end{remark}

In fact, more is true.

\begin{lemma}\label{lem:AUP_Var}
	If the AUP holds for $\overline{a}$ in a block $B \in \Defc{c}{n+m}$, then it also holds in $\pos(B)$.
\end{lemma}
\begin{proof}
	Suppose $B = P(B) \setminus \bigcup N(B)$ is a block
	in $\Defc{c}{n + m}$ and $\overline{a} \in \dom^n$ has the AUP
	in $B$, i.e. there exists a unique $\overline{b}\in
	\dom^m$
	such that $(\overline{a}, \overline{b}) \in B$. We show that if
	$(\overline{a},\overline{y}) \in P(B)$, then $\overline{y} = 
	\overline{b}$. 
    
    Let $P(B)^{\overline{a}}$ denote the 
	projection on the $\bar{y}$-coordinates when $\overline{x} = 
	\overline{a}$ is fixed, 
	\[
		P(B)^{\overline{a}} := \{\overline{y} \in \dom^m | 
		(\overline{a},\overline{y}) \in P(B)\}.
	\]
    Similarly, for each $N \in N(B)$, 
	let $N^{\overline{a}}$ be the corresponding projection of $N$. Clearly,
    each of these projections is a 
	variety. Note that, for each $N \in N(B)$, $N^{\overline{a}} \subsetneq P(B)^{\overline{a}}$ as 
	$N \subseteq P(B)$ and  $\overline{b} \in P(B)^{\overline{a}}\setminus
	N^{\overline{a}}$. Further, note that the singleton $\{\overline{b}
	\}$ is also a subvariety of $P(B)^{\overline{a}}$. Since
	$\overline{a}$ has the AUP in $B$, we have,
	 \[
		 P(B)^{\overline{a}} = \{\overline{b}\} \cup 
		 \bigcup\limits_{N\in N(B)}N^{\overline{a}}.
	 \]
	 But by Proposition~\ref{prop:generic} no variety can be expressed as a finite
	union of its proper subvarieties. Thus, we must have that 
	$\{\overline{b}\}$ is not proper, i.e. $P(B)^{\overline{a}} = 
	\{\overline{b}\}$. Thus, $\overline{a}$ has the AUP in $P(B)$.
\end{proof}

Now, we define (boolean) polynomial
functions. Indeed, interpreting meet as multiplication and symmetric difference as addition, a 
$\overline{c}$-term $t(\overline{x})$ with $n$ variables can be seen as a 
multivariate polynomial with coefficients from $\overline{c}$. 

\begin{definition}
	A function 
	$\eta: \dom^n \to \dom^m$ is said to be a (boolean)
	\textit{$\overline{c}$-polynomial} if there are 
	$\overline{c}$-terms $t_1(\overline{x}), 
    \dots, t_m(\overline{x})$ such that
	\[
		\eta(\overline{a}) = (t_1(\overline{a}), \dots, t_m(\overline{a}))
		\text{ for all }\overline{a} \in \dom^n. 
	\]
\end{definition}

\begin{lemma}\label{lem:AUP_poly}
	Suppose $V \in \Varc{c}{n+m}$ and $(\overline{a},\overline{b})
	\in V$. If $\overline{a}$ has the AUP in $V$, then there is 
	a $\overline{c}$-polynomial $\eta:\dom^n \to \dom^m$ such that 
	$\eta(\overline{a}) = \overline{b}$.
\end{lemma}
\begin{proof}
	We prove the existence of $\eta$ by induction on $m=|\overline{b}|$. 
	
    For the base case, assume $|\overline b|=1$ and $\overline{b} = b$. Let $V$ be 
	defined by the $\overline{c}$-formula $t(\overline{x},y) = 0$.
	We know from Proposition~\ref{prop:normalform}, that there are $\overline{c}$-terms $t_1(\overline{x})$ and $t_2(\overline{x})$, such that 
	$(t(\overline{x},y) = 0) \equiv 
	(t_1(\overline{x}) \le y \le t_2(\overline{x}))$ (modulo $\ABA$). 

	Since $(\overline{a},\overline{b})\in V$, we must have that
	$(t_1(\overline{a}) \le b \le t_2(\overline{a}))$.
	Furthermore, in this formulation, the AUP is equivalent to 
	$(t_1(\overline{a}) = b = t_2(\overline{a}))$. Then 
	setting $\eta(\bar x) := t_1(\bar x)$, we have 
	that $\eta(\overline{a}) = b$.

	For the inductive case, assume that the statement is true whenever 
	$\vert\overline{b}\vert = m$. Let $V \in \Varc{c}{n+(m+1)}$ be 
	defined by $t(\overline{x},\overline{y},z) = 0$, and let 
	$\overline{a}$ have the AUP in $V$, i.e. there is a 
	unique $(\overline{b},b')$ with $|\overline b|=m$ such that $(\overline{a},\overline{b},
	b') \in V$. As before, by Proposition~\ref{prop:normalform} there are
	$\overline{c}$-terms $t_1(\overline{x}, \overline{y})$ and
	$t_2(\overline{x},\overline{y})$ such that
	\[
		(t(\overline{x},\overline{y},z) = 0) \equiv 
		(t_1(\overline{x},\overline{y}) \le z 
		\le t_2(\overline{x},\overline{y}))\quad\text{(modulo }\ABA)
	\]
	Consider $U \in \Varc{c}{n+m}$ defined by $t_1(\overline{x},
	\overline{y}) \le t_2(\overline{x},\overline{y})$. By Remark
	\ref{AUP_proj}, $\overline{a}$ has the AUP in $U$.
	Then the induction hypothesis yields a 
    $\overline{c}$-polynomial $\eta$ satisfying $\eta(\overline{a}) = \overline{b}$.
    
    Since $\overline{a}$ has the AUP in $V$, so does $(\overline{a},\overline{b})$ in $V$. Thus, we must have that
	$t_1(\overline{a}, \overline{b}) = b' = 
	t_2(\overline{a}, \overline{b})$. Finally, setting $\eta_{m+1}(\overline{a}'):=t_1(\overline{a}',\eta(\overline{a}'))$ for $\overline{a}'\in \dom^n$ we have that $(\eta,\eta_{m+1})$ is the required
	$\overline{c}$-polynomial satisfying $(\eta,\eta_{m+1})(\overline{a}) = 
	(\overline{b}, b')$.
\end{proof}

\begin{remark}
The polynomial $\eta$ constructed in the proof above solely depends on the defining formula for the variety, and not on the point $\bar a$.
\end{remark}

We combine all the different consequences of the AUP that we have seen so far to prove the IFT. We prove the following equivalent formulation of Theorem~\ref{thm:1}.

\begin{manualtheorem}{1}[Implicit Function Theorem]
	Let $A \in \Atc{c}{n+m}$ and $(\overline{a},\overline{b}) \in A$. Suppose 
    $\overline{a}$ has the AUP in $A$. Then, 
	there is a $\overline{c}$-polynomial $\eta : \dom^n \to \dom^m$,
	such that $A$ is the graph of $\eta$ restricted to the appropriate domain.
\end{manualtheorem}

\begin{proof}[Proof of Theorem \ref{thm:1}]
    Let $A_{\overline{x}}$ be the projection of $A$ on the $\overline{x}$-coordinates.
	Since $\overline{a}$ has the AUP in $A$, we know from Lemma 
	\ref{lem:AUP_Var} that $\overline{a}$ has the AUP in $\pos(A)\in
	\Varc{c}{n+m}$. Then Lemma \ref{lem:AUP_poly} yields a
	$\overline{c}$-polynomial $\eta:\dom^n \to \dom^m$ satisfying 
	$\eta(\overline{a}) = \overline{b}$. We show that the graph of $\eta$ restricted
    to $A_{\overline{x}}$, denoted by
	$\operatorname{Gr} (\eta\vert_{A_{\overline{x}}})$ is exactly $A$.

	Define $U := \operatorname{Gr}(\eta)$ by $(\overline{y} = 
	\eta(\overline{x}))$. Clearly $U\in \Defc{c}{n+m}$ 
	and notice that $(\overline{a},\overline{b})
	\in U \cap A$. Thus, we have that $\emptyset \subsetneq U \cap A
	\subseteq A$. Since $A\in\Atc{c}{n+m}$, we get $U \cap A = A$, i.e. $A \subseteq U$ and hence $\operatorname{Gr} (\eta\vert_{A_{\overline{x}}}) = A$, as required.
\end{proof}





To extend the usefulness of the IFT, we consider
a case where the AUP holds `in both directions'. In order to state it, 
we first define the \textit{opposite} of a definable set.

\begin{definition}
	For $A \in \Defc{c}{n+m}$, let $A^{op} := \{(\overline{y}, 
	\overline{x}) \mid (\overline{x}, \overline{y}) \in A\}$. 
	Note that $A^{op} \in \Defc{c}{m+n}$.
\end{definition}

\begin{proposition}\label{prop:atomBiject}
	Let $A \in \Atc{c}{n+m}$ and $(\overline{a},\overline{b})
	\in A$. If $\overline{a}$ has the AUP in $A$ and
	$\overline{b}$ has the AUP in $A^{op}$, then $A$ is the graph
	of a bijection between the projections $A_{\overline{x}}$ and $A_{\overline{y}}$.
\end{proposition}
\begin{proof}
	We use the IFT twice, once for $(\overline{a},\overline{b})\in A$ to get a $\overline{c}$-polynomial $\eta:\dom^n \to \dom^m$, 
	and then for $(\overline{b},\overline{a})\in A^{op}$ to get a $\overline{c}$-polynomial $\epsilon:\dom^m \to \dom^n$.
	For brevity, let $\tilde\eta := \eta\vert_{A_{\overline{x}}}$. We prove
	that $\tilde\eta$ is a bijection onto 
    $A_{\overline{y}}$. The IFT 
    guarantees that $\tilde\eta$ is surjective onto
    $A_{\overline{y}}$. It only remains to show that
    it is injective.

	Now let $a_1, a_2 \in A_{\overline{x}}$ satisfying $\tilde\eta(a_1) = 
	\tilde\eta(a_2)$. Let $b_0 = \tilde\eta(a_1) = \tilde\eta(a_2)$, then $(b_0,a_1),(b_0,a_2)\in A^{op}$. Now since $A^{op}$ is the graph of 
    $\epsilon\vert_{A_{\overline{y}}}$, we must 
	have that $a_1 = \epsilon(b_0) = a_2$. Therefore, $\tilde\eta$ is 
	injective.
\end{proof}


The above corollary provides us with a test to check
whether two atoms are in bijection. Since atoms are cores of appropriate varieties (Corollary~\ref{prop:atomvar}),
it seems natural to ask whether this bijection can be extended to one between these varieties. In other words, can we extend a bijection between atoms 
to a bijection between the corresponding positive parts? 
The next theorem answers this question in the affirmative.

\begin{theorem}[Extension theorem]\label{thm:ext}
	Let $A_1 \in \Atc{c}{n},\ A_2 \in \Atc{c}{m}$ and 
	$f:A_1 \to A_2$ be a $\overline{c}$-definable bijection. Then, 
	there is a $\overline{c}$-polynomial $\eta:\dom^n\to\dom^m$, 
	such that $\eta$ extends $f$ and $\eta\vert_{\pos(A_1)}$ is a
	bijection between $\pos(A_1)$ and $\pos(A_2)$. Furthermore, 
	there is a $\overline{c}$-polynomial $\epsilon:\dom^m\to\dom^n$
	such that $\epsilon\vert_{\pos(A_2)}=\left(\eta\vert_{\pos(A_1)}\right)^{-1}$.
\end{theorem}
\begin{proof}
	Since $A_1 \in \Atc{c}{n}$, Proposition~\ref{prop:bijatom} yields that
	$A:= \operatorname{Gr}(f)$ is an atom. Since $f$ is the graph of
	a bijection, every $\overline{a} \in A_1$ has the $AUP$ in $A$. Then 
	applying the IFT yields a $\overline{c}$-polynomial function $\eta:\dom^n\to\dom^{m}$ such that $\eta|_{A_1}=f$. Similarly, we obtain a 
    $\overline{c}$-polynomial $\epsilon:\dom^{m} \to \dom^{n}$ such that 
	$\operatorname{Gr}(\epsilon|_{A_2}) = A^{op}$. We prove
	that $\eta$ and $\epsilon$ are the required polynomials. For 
	brevity, let $\tilde\eta$ and $\tilde\epsilon$ be the
	restrictions of $\eta$ and $\epsilon$ to $\pos(A_1)$ and $\pos(A_2)$ 
	respectively.

	We make the following two claims:
	\begin{enumerate}
		\item $\operatorname{Im}(\tilde\eta)\subseteq \pos(A_2)$\\ 
	Suppose $\pos(A_2)$ is defined by the 
	formula $t(\overline{y}) = 0$. Define $V \in \Varc{c}{n}$ 
	by $(t(\eta(\overline{x})) = 0)$.
	Since $\eta(A_1) = A_2 \subseteq
	\pos(A_2)$, we have $A_1 \subseteq V$. Then Corollary~\ref{cor:corecontain} gives that $\pos(A_1)
	\subseteq V$, i.e. $\eta(\pos(A_1)) \subseteq \pos(A_2)$, as required.
	
		\item $\tilde\epsilon\circ\tilde\eta = 1_{\pos(A_1)}$\\
	Suppose $U$ is a variety defined by the formula $(\overline{x} = 
	\epsilon(\eta(\overline{x})))$. Since $\eta\vert_{A_1} = f$ and
	$\epsilon\vert_{A_2} = f^{-1}$, we have that $(\epsilon\circ\eta)|_{A_1}=1_{A_1}$ and hence $A_1 \subseteq U$. Thus, 
	Corollary~\ref{cor:corecontain} gives 
	$\pos(A_1)\subseteq U$. In other words, using $(1)$ above, we have $\tilde\epsilon\circ\tilde\eta = 
	1_{\pos(A_1)}$.
	\end{enumerate}
	A symmetric argument shows that $\tilde\eta\circ\tilde\epsilon = 1_{\pos(A_2)}$ . This completes the proof.
\end{proof}

\section{The Ordered Monoid of Colors}

\label{sec:colors}

The Extension Theorem essentially says that
every definable map between definable sets is nothing but 
restrictions of polynomial maps between varieties glued 
together. This suggests that studying 
varieties upto polynomial bijections is
enough to understand the structure of
definable sets upto definable bijections.
Motivated by this, we study the structure induced by 
polynomial maps on the set of varieties. 

Define a relation on $\vare$ as follows: $V \approx W$ if and only if
there exists a polynomial map $\eta$ such that $\eta\vert_{V}$ is a 
bijection between $V$ and $W$. We show that this is an equivalence 
relation and hence define the quotient $\mathbb{M}:=\vare/{\approx}$.

The first goal is to show that $\mathbb{M}$ forms a monoid with respect to the 
operation induced by the Cartesian product on varieties (Remark~\ref{prop:Mmonoid}), 
which generates the integral monoid ring in Theorem~\ref{thm:2}.
In fact, we show that $\mathbb{M}$ forms an ordered monoid (Proposition~\ref{prop:MordMonoid}).
We call the elements of $\mathbb{M}$ \emph{colors}, and hence 
we will refer to $\mathbb{M}$ as the \emph{ordered monoid of 
colors}. Throughout the rest of the paper
we use fraktur letters $\mathfrak{A}, \mathfrak{B}, \mathfrak{C}, 
\dots$ to denote colors. We say $\mathfrak{A}$ is the color of $V$, 
written $\lb V\rb=\mathfrak A$, if $V \in \mathfrak{A}$.

We first show that $\approx$ is an equivalence relation on
$\vare$. It is clearly reflexive and transitive, it only remains to
show that it is symmetric. We note the following lemma before the 
proof of symmetricity.

\begin{lemma}\label{lem:polyCore}
	Suppose $V \in \varen$ and $\eta,\ \mu : \dom^n \to \dom^m$ 
	are polynomial maps such that $\eta(\overline{a}) = 
	\epsilon(\overline{a})$ for each $\overline{a} \in \core(V)$. 
	Then $\eta(\overline{a}) = \epsilon(\overline{a})$ for all
	$\overline{a} \in V$.
\end{lemma}
\begin{proof}
	Consider $W \in \varn$ defined by the formula 
	$\eta(\overline{x}) = \epsilon(\overline{x})$. Since
	$\core(V) \subseteq W$, an application of Corollary~\ref{cor:corecontain} yields $V \subseteq W$, as required.
\end{proof}

The proof of symmetricity follows from the next proposition.

\begin{proposition}\label{prop:varPolyInj}
	Let $V \in \varen$ and $\eta:\dom^n \to \dom^m$ be a polynomial 
	map such that $\eta\vert_{V}$ is injective,
	then $\eta(V) \in \vare$. Further there is a polynomial 
	$\epsilon : \dom^m \to \dom^n$ such that 
	$\epsilon\vert_{\eta(V)} = \eta\vert_{V}^{-1}$.
\end{proposition}
\begin{proof}
	Let $\overline{c}$ be a parameter set appropriate for both 
	$V$ and $\eta$.
	Consider the restriction $f := \eta\vert_{\core(V)}$. Since
	$f$ is injective and $\core(V) \in \Atc{n}{c}$, Lemma~\ref{prop:bijatom}
	yields that $A := \operatorname{Im}(f)$ is an atom. Then the
	Extension Theorem yields $\overline{c}$-polynomials
	$\mu$ and $\epsilon$ such that $\mu\vert_{\core(V)} = f$ and
	$\mu\vert_{V}$ is a bijection between $V$ and $\pos(A)$ with 
	inverse $\epsilon\vert_{\pos(A)}$. 
	Now by Lemma \ref{lem:polyCore}, since $\mu$ and $\eta$ agree
	on $\core(V)$, they must agree on $V$. Hence
	$\eta(V) = \mu(V) = \pos(A)$ so that $\eta(V) \in \vare$ and $\epsilon\vert_{\eta(V)} = \eta\vert_V^{-1}$.
\end{proof}

\begin{remark}\label{rem:varCorePoly}
	Note that in the above proof, we have that whenever $\eta$ is a 
	polynomial bijection between $V$ and $\eta(V)$, the restriction, 
	$\eta\vert_{\core(V)}$, is a bijection between $\core(V)$ and 
	$\core(\eta(V))$. Here the core is defined with respect to any parameter
	set $\overline{c}$ that defines $V$ and $\eta$.
\end{remark}

\begin{remark}\label{prop:Mmonoid}
    The set of colors, $\mathbb M$, forms a monoid with respect to the operation induced
    by the Cartesian product on $\vare$. For $\mathfrak{A}, \mathfrak{B} \in\mathbb M$, we define
	$\mathfrak{A} \cdot \mathfrak{B} := \lb V \times W\rb$ for any $V \in \mathfrak{A}$ and $W \in \mathfrak{B}$, . The color $\mathbbm{1} := \lb \{0\} \rb$ serves as the identity for the operation.
\end{remark}

We now show that $\mathbb{M}$ forms a poset by `borrowing' the 
inclusion relations on $\varen$.

\begin{definition}
	Define the relation $\le$ on $\mathbb{M}$, given by
	$\mathfrak{A} \le \mathfrak{B}$ if and only if there exists
	$V \in \mathfrak{A},\ W \in \mathfrak{B}$, such that 
	$V \subseteq W$.
\end{definition}

We note the following observation, which will help us to prove the 
antisymmetry of $\le$.

\begin{lemma}\label{lem:colorSubset}
	Let $\mathfrak A \in \mathbb M$. Suppose $V, W \in \mathfrak{A}$ satisfying $W \subseteq V$, then $W = V$.
\end{lemma}
\begin{proof}
	Since $V \approx W$, there exists a polynomial bijection
	$\eta : V \to W$. Let $\overline{c}$ be a parameter set 
	appropriate for $V,\ W\text{, and }\eta$. Suppose for
	contradiction $W \subsetneq V$, then since $\eta$ is a bijection,
	we have $\eta(W) \subsetneq \eta(V) = W$. In fact, we get an 
	infinite descent, $V \supsetneq \eta(V) \supsetneq \eta^2(V)
	\supsetneq \dots$, where for each $r \in \mathbb{N}$, 
	$\eta^{r}(V) \in \Defc{c}{n}$. But this contradicts the fact
	that $\Defc{c}{n}$ is finite (Proposition~\ref{prop:deffinite}). Thus, we have that $W = V$.
\end{proof}


\begin{proposition}\label{prop:MordMonoid}
	The quadruple $(\mathbb{M}, \cdot, \mathbbm{1},\le)$ is an ordered commutative monoid.
\end{proposition}
\begin{proof}
    We only show that $(\mathbb{M}, \le)$ is a poset, since the compatibility of 
    the operation $\cdot$ with $\le$ is trivial.
    
	The relation $\le$ is clearly reflexive, we show that it is also transitive and 
	antisymmetric. Suppose $\mathfrak{A} \le \mathfrak{B}$ and
	$\mathfrak{B} \le \mathfrak{C}$, i.e. there exists 
	$U \in \mathfrak{A}$, $V_1, V_2 \in \mathfrak{B}$, and
	$W \in \mathfrak{C}$ satisfying $U \subseteq V_1$
	and $V_2 \subseteq W$. Since $V_1 \approx V_2$, there exists
	a polynomial bijection $\eta : V_1 \to V_2$. Then by Proposition
	\ref{prop:varPolyInj}, $\eta(U) \in \mathfrak{A}$ and 
	$\eta(U) \subseteq V_2 \subseteq W$. Thus, $\mathfrak{A} \le 
	\mathfrak{C}$, so that $\le$ is transitive.
	
	Suppose $\mathfrak{A} \le \mathfrak{B}$ and $\mathfrak{B} \le
	\mathfrak{A}$. From the above argument, there are 
    varieties $U,\ V \in \mathfrak{A}$ and $W \in \mathfrak{B}$ 
	satisfying $U \subseteq W \subseteq V$. Then applying Lemma
	\ref{lem:colorSubset} to $U$ and $V$ yields $U = V$. Thus, $\mathfrak{A} = 
    \mathfrak{B}$.
\end{proof}

To conclude the section we show that the two notions of bijections
between varieties, namely definable and polynomial bijections, are 
``equivalent". Moreover, these are also ``equivalent" to 
definable/polynomial bijections between their respective cores.

\begin{proposition}\label{prop:TFAE}
	Let $V, W \in \vare$, and $\overline{c}$ be an appropriate 
	parameter set for $V$ and $W$. Then the following statements are equivalent:
	\begin{enumerate}
	\item $V$ and $W$ are in $\overline{c}$-definable bijection;
	\item $V$ and $W$ are in $\overline{c}$-polynomial bijection;
	\item $\core(V)$ and $\core(W)$ are in $\overline{c}$-polynomial 
		bijection; and
	\item $\core(V)$ and $\core(W)$ are in $\overline{c}$-definable 
		bijection.
	\end{enumerate}
\end{proposition}
\begin{proof}
    Note that $(2) \implies (3)$ follows Remark~\ref{rem:varCorePoly}, $(3) \implies (4)$ is trivially true, and $(4) \implies (1)$ is exactly the Extension Theorem. Then it
    only remains to show that $(1) \implies (2)$. 
    
	Suppose $f : V \to W$ is a $\overline{c}$-definable bijection.
	Then the restriction $f\vert_{\core(V)}$ is a bijection between
	$\core(V)$ and some $A \subseteq W$. From Proposition~\ref{prop:bijatom}, $A$ is an
	atom, and an application of the Extension Theorem
	yields a $\overline{c}$-polynomial bijection 
	$\eta : V \to \pos(A)$. Since $A \subseteq W$ and 
	$W$ is a variety, Corollary~\ref{cor:corecontain} gives that $\pos(A) \subseteq W$. Thus, 
	$\lb V\rb \le \lb W\rb$. Arguing symmetrically using $f^{-1}$, we get
	that $\lb W\rb \le \lb V\rb$. Since  $\le$ is antisymmetric, we have 
	that $\lb V\rb = \lb W\rb$. In particular, $\pos(A) = W$ so that $\eta$ is the required $\overline{c}$-definable
    polynomial bijection.   
\end{proof}



\section{The Grothendieck Ring Computation}

\label{sec:ring}

The last section is dedicated to proving that the Grothendieck ring of $\BA$ is
isomorphic to the integral monoid ring, $\mathbb{ZM}$, associated with the monoid
of colors, $\mathbb{M}$. Formally, this is the set of functions from 
$\mathbb{M}$ to $\mathbb{Z}$ having finite support equipped with pointwise addition
and convolution product. It will also be useful to view it as the set of 
	 formal sums $\displaystyle\sum_{\mathfrak{A}\in \mathbb{M}}
	 r_{\mathfrak{A}}\mathfrak{A}$, where $r_{\mathfrak{A}} \in 
	 \mathbb{Z}$ for all $\mathfrak{A}$ with $r_{\mathfrak{A}}=0$ for all but finitely many $\mathfrak{A}\in \mathbb{M}$.

Following the proof of the computation of the Grothendieck ring of a module \cite{Kuber1}, we recall the construction of a function that `counts' the number of occurrences of a fixed variety $V$ in a block $B$. Since a block is the difference between a variety and a finite union of its proper
subvarieties, it suffices to `count' the number of occurrences of $V$ in a
finite union of varieties. This count, known as the \textit{local characteristic} depends on the Euler characteristic of some abstract simplicial complex, which we now recall.
\begin{definition}
	An \textit{abstract simplicial complex} is a 
	pair ($X, \mathcal{K})$, where $X$ is a finite set and 
	$\mathcal{K}$ is a collection of subsets of $X$ satisfying
	\begin{itemize}
		\item $\emptyset\in\mathcal K$;
        \item $\{x\} \in \mathcal{K}$ for each $x \in X$; and
		\item If $F \in \mathcal{K}$ and $F' \subseteq F$ then $F' \in \mathcal{K}$.
	\end{itemize}
\end{definition}

Say that $\mathcal{K}$ is a complex to mean $(\bigcup \mathcal{K}, 
\mathcal{K})$ is an abstract simplicial complex. The elements of $\mathcal{K}$ are called 
faces of the complex while the elements of $\bigcup\mathcal{K}$ are called the 
vertices of the complex. The \textit{Euler characteristic} of a complex $\mathcal{K}$ is defined as 
    $\displaystyle \chi(\mathcal{K}) := \sum_{n=0}^{\infty}(-1)^n|\{F\in\mathcal K\mid |F|=n+1\}|$.

\begin{definition}\cite[Sections~3.2,\,3.5]{Kuber1}
	Let $\alpha \in \mathcal{A}$ and $V\in\vare$. Set $\delta(\alpha,V) :=\begin{cases} 1&\text{if }V \subseteq \bigcup\alpha;\\0&\text{otherwise},\end{cases}$ and 
    $\mathcal{N}(\alpha, V) := \{W \in \alpha \mid V \subsetneq W\}$. 
    Construct a complex $\mathcal{K}(\alpha, V)$ as follows: the 
	vertex set is $\mathcal{N}(\alpha, V)$, and say that 
	a nonempty  $\beta \subseteq \mathcal{N}(\alpha, V)$ is a face of 
	$\mathcal{K}(\alpha, V)$ if and only if $V \subsetneq \bigcap 
	\beta$. The \textit{local characteristic} of $V$ at $\alpha$ is defined
	to be the integer $\kappa(\alpha,V) 
	:= \chi(\mathcal{K}(\alpha,V)) - 
	\delta(\alpha, V)$. For a block $B$, we define the local 
	characteristic of $V$ at $B$ by
	$\kappa(B, V) = \kappa(\pos(B), V) - \kappa(\negg(B), V)$.
\end{definition}


\begin{remark}\label{rem:kappa_nonneg}
For a fixed $\alpha \in \mathcal{A}$, $\kappa(\alpha, V)$ is nonzero
for all but finitely many $V \in \vare$. In particular, if 
$\kappa(\alpha, V)$ is nonzero, then $V \subseteq \bigcup\alpha$. 
For a block $B$, it follows that if $\kappa(B,V) \ne 0$, then 
$V \subseteq \pos(B)$.
\end{remark}

\begin{definition}\label{def:Col}\cite[Sections~3.2-3.5]{Kuber1}
	The \textit{colored
	global characteristic} of a definable set $D$ with respect to $\mathfrak A\in \mathbb{M}$, denoted $\Lambda_\mathfrak A(D)$, is defined as follows, in increasing order of complexity:
    \begin{enumerate}
        \item $\Lambda_{\mathfrak{A}} (\bigcup\alpha):= -\displaystyle\sum_{V \in \mathfrak{A}}
	\kappa(\alpha, V)$ for $\alpha\in\mathcal A$, where the sum is 
	finite thanks to the above remark; and
    \item $\Lambda_{\mathfrak{A}}(B):= -\displaystyle\sum_{V \in 
		\mathfrak{A}}\kappa(B, V)$ for a block B;

\item $\displaystyle\Lambda_\mathfrak A(D):=\sum_{i=1}^r\Lambda_\mathfrak A(B_i)$ for any partition $\displaystyle D=\bigsqcup_{i=1}^r B_i$, of D into blocks, which is independent of the choice of the partition thanks to \cite[Theorem~3.3.4]{Kuber1} and its generalization in \cite[Section~3.5]{Kuber1}. Note that the above definition also 
	ensures that $\Lambda_{\mathfrak{A}}(B):= \Lambda_{\mathfrak{A}}
	(P(B)) - \Lambda_{\mathfrak{A}}(\bigcup N(B))$ for a block $B$.
    \end{enumerate}
\end{definition}

\begin{remark}\label{rem:globalBlock}
	Given $\alpha \in \mathcal{A}$, if
    $W \in \vare$ satisfies
	$\bigcup\alpha\subseteq W$, then Remark \ref{rem:kappa_nonneg} gives $\Lambda_{\mathfrak{A}}(\alpha) = \displaystyle 
	\sum_{\substack{V \in \mathfrak{A}\\V \subseteq W}}
	-\kappa(\alpha, V)$.
\end{remark}

In view of the observation above, we note a computation that will be useful later.

\begin{lemma}\label{lem:atomEv}
	Let $A \in \Atc{c}{n}$ and $\mathfrak{A} := \lb\pos(A)\rb$. Then $\Lambda_{\mathfrak{A}}(A)=1$.
\end{lemma}
\begin{proof}
	We have 
	\begin{equation*}
    \begin{aligned}
	    \Lambda_{\mathfrak{A}}(\pos(A)) &= 
		\displaystyle \sum_{\substack{V \in \mathfrak{A}\\V \subseteq
		\pos(A)}} -\kappa(\pos(A), V) && \hfill \text{(Remark \ref{rem:globalBlock}})\\
        &= -\kappa(\pos(A), \pos(A)) && \hfill \text{(Proposition \ref{lem:colorSubset}})\\
        &= \delta(\{\pos(A)\}, \pos(A)) - \chi(\mathcal{K}(\{\pos(A)\}, \pos(A)))\\
        &= 1 - 0 && \hfill \text{(Since the complex is empty)}\\
        &= 1.
    \end{aligned}
	\end{equation*}
    It also follows from Proposition \ref{lem:colorSubset} that 
	$\Lambda_{\mathfrak{A}}(\bigcup \negg(A))$ is the empty sum,
	and hence equals $0$.
	Therefore, $\Lambda_{\mathfrak{A}}(A) = 
	\Lambda_{\mathfrak{A}}(\pos(A))-\Lambda_{\mathfrak{A}}(\bigcup \negg(A))=1 - 0 = 1$ , as required.
\end{proof}



The next result states that colored global characteristics are preserved under
definable bijections and it is the ABA-analogue of \cite[Theorem~3.5.9]{Kuber1}, which in turn is the colored analogue of \cite[Theorem~3.4.1]{Kuber1}.

\begin{theorem}\label{thm:bijPreserve}
	Let $D,D'\in\Def$ and $f : D \to D'$ be a definable
	bijection. Then, for every $\mathfrak{A} \in \mathbb{M}$, 
	$\Lambda_{\mathfrak{A}}(D) = \Lambda_{\mathfrak{A}}(D')$.
\end{theorem}
    We omit the full proof but provide a sketch of the same.
    Using the finite sum decomposition in Definition \ref{def:Col}(3), thanks to \cite[Theorem~3.3.4]{Kuber1},
	for an appropriate parameter set $\overline c$ suitable for the graph of $f$, it suffices to prove the statement when $D\in \Atc{c}{n}$ for some $n$. Indeed, it follows from Proposition~\ref{prop:bijatom} that we also have $D'\in
	\Atc{c}{m}$. The rest of the proof of this theorem is identical to that of \cite[Corollary~3.4.1]{Kuber1}, except for the use of the Extension Theorem 
    instead of \cite[Corollary~3.1.9]{Kuber1}.

\begin{definition}\cite[Section~4]{Kuber1}
	The assignment $D\mapsto\displaystyle \sum_{\mathfrak{A} \in \mathbb{M}}
	 \Lambda_{\mathfrak{A}}(D)\mathfrak{A}\ $ is a well-defined function from $\Def$ to $\mathbb{ZM}$ thanks to Definition~\ref{def:Col}(3) and Remark ~\ref{rem:kappa_nonneg}, and it factors through $\Defq(\BA)$ thanks to Theorem~\ref{thm:bijPreserve}--we call the factorization the \textit{evaluation map}, and denote it as $ev : \Defq(\BA) \to \mathbb{ZM}$.
\end{definition}
\begin{proposition}
    The map $ev : \Defq(B) \to \mathbb{ZM}$ is a semiring homomorphism.
\end{proposition}

The proof is identical to that of \cite[Theorem~4.2.2]{Kuber1}, and hence is omitted here. We show that the map $ev$ is injective, after 
which the computation of the Grothendieck ring is immediate. We first note an observation.



\begin{lemma}\label{lem:maxLambda}
	Let $D = \displaystyle\bigsqcup_{i=1}^r A_i$, where $A_i \in \Atc{c}{n}$ for 
	each  $1 \le i \le r$. Let $\mathfrak{A}$ be a maximal element
	of $I = \{\lb\pos(A_i)\rb \mid 1 \le i \le r\}$. Then 
	$\Lambda_{\mathfrak{A}}(D) > 0$.
\end{lemma}

\begin{proof}
	By re-indexing, if necessary, we may assume that $\pos(A_1) \in \mathfrak{A}$.
	Then, Lemma~\ref{lem:atomEv} gives that 
	$\Lambda_{\mathfrak{A}}(A_1) = 1$. Since $\Lambda_{\mathfrak{A}}(D) = \displaystyle
	\sum_{i=1}^r \Lambda_{\mathfrak{A}}(A_i)$, it suffices to prove
	that for any other  $A_i$, $\Lambda_{\mathfrak{A}}(A_i) \ge 0$.

	Suppose on the contrary that for some $A_i$, 
	$\Lambda_{\mathfrak{A}}(A_i) < 0$. Then there is some $V \in 
	\mathfrak{A}$ such that $\kappa(A_i, V) > 0$. Then, from  
	Remark~\ref{rem:kappa_nonneg} we get that $V\subseteq\pos(A_i)$,
	and hence we have $\mathfrak{A} \le \lb\pos(A_i)\rb$ in $\mathbb{M}$. Now since
	$\mathfrak{A}$ was maximal, we must have that $\mathfrak{A}
	= \lb\pos(A_i)\rb$. Then applying Lemma~\ref{lem:atomEv} yields
	that $\Lambda_{\mathfrak{A}}(A_i) = 1$, which contradicts our 
	assumption.
\end{proof}

\begin{theorem}\label{thm:evInj}
	The map $ev : \Defq(\BA) \to \mathbb{ZM}$ is injective.
\end{theorem}
\begin{proof}
	Suppose
	$ev([D]) = ev([E])$ for $D,E\in\Def$. We show that $[D] = [E]$ in $\Defq(\BA)$.

	Let $\overline{c}$ be a parameter set suitable for both $D$ and 
	$E$. Let $D = \displaystyle \bigsqcup_{i=1}^{r}A_i$ and
	$E = \displaystyle \bigsqcup_{j=1}^{s} A_j'$, where 
	$A_i$ and $A'_j$ are $\overline{c}$-atoms. 
    Let $I := \{ \lb \pos(A_i) \rb \mid 1 \le i \le r\}$ and $J := \{ \lb \pos(A_j') \rb \mid 1 \le j \le s\}$ be multisets. Thanks to Proposition~\ref{prop:TFAE}, it is enough to show that $I = J$. We first show that it suffices to prove that when 
    $I \cap J = \emptyset$, then $I = J = \emptyset$. Indeed, setting $I' := I \setminus I\cap J$ and $J' := J \setminus I \cap J$, the definable sets $D$ and $E$ can be partitioned as $D = D' \sqcup F_1$, and $E = E' \sqcup F_2$, such that the positive parts of the atoms of $D'$ and $E'$ correspond to the multisets $I'$ and $J'$ respectively, while the positive parts of the atoms of $F_1$ and $F_2$ correspond to the multiset $I \cap J$. In particular, this means that $[F_1] = [F_2]$ and hence $ev([F_1]) = ev([F_2])$. Now since $ev([D]) = ev([D']) + ev([F_1])$ and $
    ev([E]) = ev([E']) + ev([F_2])$, we get that $ev([D']) = ev([E'])$. Then, by our 
    hypothesis, since the respective multisets $I'$ and $J'$ are disjoint, we get that $I' = J' = \emptyset$ and hence $I =I \cap J =  J$.
    
    We show the contrapositive: If $I \cup J \neq \emptyset$, then $I \cap J \neq \emptyset$.
    Suppose $I \cup J \ne \emptyset$. Say $\mathfrak{A}\in I\cup J$ is maximal with respect to the ordering on $\mathbb M$.
	Without loss of generality, let $\mathfrak{A} \in I$, with 
	$\lb\pos(A_1)\rb = \mathfrak{A}$. Since $\mathfrak{A}$ is maximal in $I \cup J$, it is maximal in
	$I$, and hence Lemma~\ref{lem:maxLambda} yields that
	$\Lambda_{\mathfrak{A}}(D) > 0$. Since $ev([D]) = ev([E])$, we
	must have that $\Lambda_{\mathfrak{A}}(E) > 0$. In particular, 
	there is some $A_j'$ such that $\Lambda_{\mathfrak{A}}(A_j')>0$.
	Thus, there exists some  $V \in \mathfrak{A}$ such that 
	$\kappa(A_j', V) \ne 0$, and hence by 
	Remark~\ref{rem:kappa_nonneg}, $V \subseteq \pos(A_j')$. Thus, we
	must have that $\mathfrak{A} \le \lb\pos(A_j')\rb$, and by 
	maximality of $\mathfrak{A}$, $\lb\pos(A_j')\rb=\mathfrak{A}$. Therefore, $\mathfrak{A} \in
    I \cap J$, as required.
\end{proof}

\begin{corollary}\label{cor:cancel}
	The semiring $\Defq(\BA)$ is cancellative.
\end{corollary}
\begin{proof}
	Suppose $[D] + [X] = [E] + [X]$ in $\Defq(\BA)$. Then we have 
	that $ev([D]) + ev([X]) = ev([E]) + ev([X])$. Now since 
	$\mathbb{ZM}$ is cancellative, $ev([D]) = ev([E])$ and hence by Theorem~\ref{thm:evInj},
	$[D] = [E]$ in $\Defq(\BA)$.
\end{proof}

\begin{corollary}\label{cor:PHP}
	An atomless boolean algebra, $\BA$, satisfies the definable Pigeonhole Principle (PHP), i.e. every definable injection from a definable set to itself is a bijection, and hence the Grothendieck ring $K_0(\BA)$ is partially ordered \cite[Theorem~4.3]{Kra}.
\end{corollary}

The proof of Theorem~\ref{thm:2} is just one step away. 

\begin{proof}[Proof of Theorem \ref{thm:2}]
	Let $S := \operatorname{Im}(ev)$. Since $ev$ is injective (Theorem~\ref{thm:evInj}), it follows that $S \cong \Defq(\BA)$.
	It is also easy to observe that $\mathbb{NM} \subseteq S 
	\subseteq \mathbb{ZM}$. Finally, note that the ring 
	completion of the semiring $\mathbb{NM}$ is isomorphic to 
	$\mathbb{ZM}$, then by the universal property of the ring completion, we have that $K_0(\BA) \cong \mathbb{ZM}$.
\end{proof}

\section*{Declarations}
\subsection*{Acknowledgements}
A.K. thanks Mihir Mittal for discussions on the topic.

\subsection*{CRediT Roles}
A.K.: Conceptualization, Methodology, Supervision, Writing-review and editing, contributed to all sections. 

N.R.: Investigation, Validation, Formal Analysis, Writing - original draft, Writing - review and editing, contributed to sections 1-4 

H.S.: Investigation, Formal Analysis, contributed to all sections. 

A.U.: Investigation, Validation, Formal Analysis, Writing - original draft, Writing - review and editing, contributed to sections 1, 5, 6, 7.

\subsection*{Funding} The authors received no financial support for this research.

\subsection*{Data availability} This manuscript has no associated data.

\subsection*{AI use statement} Generative AI was not used in research or in preparation of this manuscript.

\subsection*{Competing interests} The authors have no competing interests.

\subsection*{Financial interests}
The authors have no financial interests.

\subsection*{Conflicts of interest}
The authors have no conflicts of interest.

\subsection*{Ethical approval}
Not applicable.

\bibliographystyle{alpha}
\bibliography{main}
\vspace{0.2in}

\noindent{}Amit Kuber\\
Indian Institute of Technology Kanpur\\
Uttar Pradesh, India\\
Email 1: \texttt{askuber@iitk.ac.in}\\
Email 2: \texttt{expinfinity1@gmail.com}\\
Phone: (+91) 512 259 6721

\vspace{0.2in}

\noindent{}Naren Ramesh\\
Faculty of Arts \& Science\\
University of Toronto\\
ON, M5S 1A1, Canada\\
Email 1: \texttt{naren.rameshb@gmail.com}\\
Email 2: \texttt{naren.ramesh@mail.utoronto.ca}

\vspace{0.2in}

\noindent{}Himanshu Shukla\\
Past affiliation: Indian Institute of Technology Kanpur\\
Uttar Pradesh, India\\
Email: \texttt{hshukla.math04@gmail.com}\\

\noindent{}Current Affiliation: Faculty for Informatics and Data Science\\University of Regensburg\\93040 Regensburg, Germany\\Email: \texttt{himanshu.shukla@informatik.uni-regensburg.de}

\vspace{0.2in}

\noindent{}Aneesh Ukidve\\
National Institute of Science Education and Research\\
Bhubaneswar, 752050, Odisha, India\\
Email: \texttt{ukidveaneesh@gmail.com}\\

\end{document}